\documentclass[11pt]{amsart}

\usepackage[foot]{amsaddr}

\usepackage{amssymb,amsfonts,amsmath,graphicx,verbatim,amsthm,calc}
\usepackage{color}
\usepackage{xcolor}
\usepackage{newfloat}
\usepackage{hyperref}
\usepackage{tikz}
\hypersetup{
hidelinks,backref=true,pagebackref=true,hyperindex=true,
    colorlinks=true,       
    linkcolor=violet,          
    citecolor=green,        
    filecolor=magenta,      
    urlcolor=cyan           
}

\colorlet{genial}{black} 
\colorlet{genialsol}{black}

\makeatletter

\newtheoremstyle{genialnumbox}
{7pt}
{7pt}
{\normalfont}
{}
{\small\bf\sffamily\color{genial}}
{\;}
{0.25em}
{%
{\small\sffamily\color{genial}\thmname{#1}}%
{\nobreakspace\thmnumber{\@ifnotempty{#1}{}\@upn{#2}}}
\thmnote{{\nobreakspace\the\thm@notefont\sffamily\bfseries\color{black}\nobreakspace(#3)}} 
}

\newtheoremstyle{blacknumex}
{7pt}
{7pt}
{\normalfont}
{} 
{\small\bf\sffamily}
{\;}
{0.25em}
{%
{\small\sffamily\color{genial}\thmname{#1}}%
{\nobreakspace\thmnumber{\@ifnotempty{#1}{}\@upn{#2}}}
\thmnote{{\nobreakspace\the\thm@notefont\sffamily\bfseries\color{black}\nobreakspace(#3)}} 
}

\newtheoremstyle{blacknumbox} 
{7pt}
{7pt}
{\normalfont}
{}
{\small\bf\sffamily}
{\;}
{0.25em}
{%
{\small\sffamily\color{genial}\thmname{#1}}%
{\nobreakspace\thmnumber{\@ifnotempty{#1}{}\@upn{#2}}}
\thmnote{{\nobreakspace\the\thm@notefont\sffamily\bfseries\color{black}\nobreakspace(#3)}} 
}

\newtheoremstyle{genialnum}
{7pt}
{7pt}
{\normalfont}
{}
{\small\bf\sffamily\color{genial}}
{\;}
{0.25em}
{%
{\small\sffamily\color{genial}\thmname{#1}}%
{\nobreakspace\thmnumber{\@ifnotempty{#1}{}\@upn{#2}}}
\thmnote{{\nobreakspace\the\thm@notefont\sffamily\bfseries\color{black}\nobreakspace(#3)}} 
}

\makeatother

\newcounter{skip_points}
\RequirePackage[framemethod=default]{mdframed} 

\newmdenv[skipabove=\value{skip_points}pt,
skipbelow=\value{skip_points}pt,
backgroundcolor=black!5,
linecolor=genial,
innerleftmargin=5pt,
innerrightmargin=5pt,
innertopmargin=10pt,
leftmargin=0cm,
rightmargin=0cm,
innerbottommargin=10pt]{tBox}

\newmdenv[skipabove=\value{skip_points}pt,
skipbelow=\value{skip_points}pt,
rightline=false,
leftline=false,
topline=false,
bottomline=false,
backgroundcolor=genial!10,
linecolor=genial,
innerleftmargin=5pt,
innerrightmargin=5pt,
innertopmargin=5pt,
innerbottommargin=5pt,
leftmargin=0cm,
rightmargin=0cm,
linewidth=4pt]{eBox}	

\newmdenv[skipabove=\value{skip_points}pt,
skipbelow=\value{skip_points}pt,
rightline=false,
leftline=true,
topline=false,
bottomline=false,
linecolor=genial!50,
innerleftmargin=5pt,
innerrightmargin=5pt,
innertopmargin=5pt,
leftmargin=0cm,
rightmargin=0cm,
linewidth=4pt,
innerbottommargin=5pt]{dBox}	

\newmdenv[skipabove=\value{skip_points}pt,
skipbelow=\value{skip_points}pt,
rightline=false,
leftline=true,
topline=false,
bottomline=false,
linecolor=gray,
backgroundcolor=black!5,
innerleftmargin=5pt,
innerrightmargin=5pt,
innertopmargin=5pt,
leftmargin=0cm,
rightmargin=0cm,
linewidth=4pt,
innerbottommargin=5pt]{cBox}

\newmdenv[skipabove=\value{skip_points}pt,
skipbelow=\value{skip_points}pt,
rightline=false,
leftline=true,
topline=false,
bottomline=false,
linecolor=gray,
innerleftmargin=5pt,
innerrightmargin=5pt,
innertopmargin=5pt,
leftmargin=0cm,
rightmargin=0cm,
linewidth=2pt,
innerbottommargin=5pt]{pBox}	

\newmdenv[skipabove=\value{skip_points}pt,
skipbelow=\value{skip_points}pt,
rightline=true,
leftline=true,
topline=false,
bottomline=false,
linecolor=genialsol,
innerleftmargin=5pt,
innerrightmargin=5pt,
innertopmargin=0pt,
leftmargin=0cm,
rightmargin=0cm,
linewidth=4pt,
innerbottommargin=0pt]{solBox}	

\theoremstyle{genialnumbox}
\newtheorem{thm1}{Theorem}[section]
\newtheorem{ithm1}[thm1]{$\star$ THEOREM}
\newtheorem{ques1}[thm1]{Question}
\newtheorem{conj1}[thm1]{Conjecture}

\theoremstyle{blacknumex}
\newtheorem{exer}{Exercise}[section]
\newtheorem{exer*}[exer]{$\ast$ Exercise}

\theoremstyle{blacknumbox}
\newtheorem{dfn1}[thm1]{Definition}

\theoremstyle{genialnum}
\newtheorem{cor1}[thm1]{Corollary}

\newtheorem{exm1}[thm1]{Example}

\newtheorem{prop1}[thm1]{Proposition}

\newtheorem{lem1}[thm1]{Lemma}

\newenvironment{thm}{\begin{tBox}\begin{thm1}}{\end{thm1}\end{tBox}}

\newenvironment{exe*}{\begin{eBox}\begin{exer*}}{\hfill{\color{genial}
\ensuremath{\diamond\diamond\diamond}}\end{exer*}\end{eBox}}
\newenvironment{dfn}{\begin{pBox}\begin{dfn1}}{\end{dfn1}\end{pBox}}	
\newenvironment{exm}{\begin{exm1}}{\hfill{\tiny%
\ensuremath{\bigtriangleup\bigtriangledown\bigtriangleup}}\end{exm1}}
\newenvironment{cor}{\begin{tBox}\begin{cor1}}{\end{cor1}\end{tBox}}	
\newenvironment{ques}{\begin{pBox}\begin{ques1}}{\end{ques1}\end{pBox}}	
\newenvironment{conj}{\begin{pBox}\begin{conj1}}{\end{conj1}\end{pBox}}	
\newenvironment{prop}{\begin{pBox}\begin{prop1}}{\end{prop1}\end{pBox}}	
\newenvironment{lem}{\begin{pBox}\begin{lem1}}{\end{lem1}\end{pBox}}

\newenvironment{lem*}[1]{\vspace{1ex}\noindent
{\bf Lemma* (#1).} [restatement]  \hspace{0.5em} \em }{ }

\newenvironment{thm*}[1]{\begin{cBox}
\vspace{1ex}\noindent 
{\bf Theorem* (#1).} [restatement]  \hspace{0.5em} }{\end{cBox}}

\theoremstyle{genialnum}

\newtheorem*{clm*}{Claim}

\newenvironment{sol}%
{\begin{solBox}
\par \noindent 
\scriptsize
{\bf Solution to ex:{\color{blue} \arabic{exer}}.}  {\color{red} \ \  :( } \\ }%
{\hfill {\color{blue} :) $\checkmark$} \end{solBox}}

\newcommand{\ENDEXER}{
{\expandafter\comment}
{\expandafter\endcomment}
}

\newtheorem{rem}[thm1]{Remark}

\makeatletter
\renewcommand{\@seccntformat}[1]{\llap{\textcolor{genial}{\csname the#1\endcsname}\hspace{1em}}}                    
\renewcommand{\section}{\@startsection{section}{1}{\z@}
{-4ex \@plus -1ex \@minus -.4ex}
{1ex \@plus.2ex }
{\normalfont\large\sffamily\bfseries}}
\renewcommand{\subsection}{\@startsection {subsection}{2}{\z@}
{-3ex \@plus -0.1ex \@minus -.4ex}
{0.5ex \@plus.2ex }
{\normalfont\sffamily\bfseries}}
\renewcommand{\subsubsection}{\@startsection {subsubsection}{3}{\z@}
{-2ex \@plus -0.1ex \@minus -.2ex}
{.2ex \@plus.2ex }
{\normalfont\small\sffamily\bfseries}}                        
\renewcommand\paragraph{\@startsection{paragraph}{4}{\z@}
{-2ex \@plus-.2ex \@minus .2ex}
{.1ex}
{\normalfont\small\sffamily\bfseries}}

\newcommand{\IP}[1]{\left\langle #1 \right\rangle}

\newcommand{\Integer}{\mathbb{Z}}

\newcommand{\Z}{\Integer}
\newcommand{\N}{\mathbb{N}}
\newcommand{\Q}{\mathbb{Q}}

\newcommand{\C}{\mathbb{C}}

\newcommand{\eps}{\varepsilon}

\newcommand{\ie}{{\em i.e.}\ }
\newcommand{\eg}{{\em e.g.}\ }

\def\squareforqed{\hbox{\rlap{$\sqcap$}$\sqcup$}}
\def\qed{\ifmmode\squareforqed\else{\unskip\nobreak\hfil
\penalty50\hskip1em\null\nobreak\hfil\squareforqed
\parfillskip=0pt\finalhyphendemerits=0\endgraf}\fi}

\newcommand{\ignore}[1]{ }

\newcommand{\vphi}{\varphi}

\newcommand{\Pp}{\mathcal{P}}

\newcommand{\AND}{\qquad \textrm{and} \qquad}

\newcommand{\define}[1]{\textbf{#1}}

\newcommand{\vir}{\mathsf{vir}}
\newcommand{\nil}{\mathsf{Nil}}
\newcommand{\chr}{\ \mathsf{char}\ }
\newcommand{\Aut}{\mathsf{Aut}}

\newcommand{\Ker}{\mathsf{Ker}}
\newcommand{\diam}{\mathsf{diam}}

\title{A reduction of the (slightly weakened) gap conjecture}
\author{Laurent Bartholdi}
\address{LB: Section de Math\'ematiques, University of Geneva, Switzerland \textsl{and} Institut Camille Jordan, Universit\'e Claude Bernard Lyon 1, France}
\email{laurent.bartholdi@gmail.com}
\author{Matthew Tointon}
\address{MT: School of Mathematics, University of Bristol, United Kingdom}
\email{m.tointon@bristol.ac.uk}
\author{Ariel Yadin}
\address{AY: Department of Mathematics, Ben-Gurion University of the Negev, Be'er Sheva, Israel}
\email{yadina@bgu.ac.il}
\thanks{LB is supported by SNSF grant TMAG-2\_216487/1. MT is supported by EPSRC grant UKRI4395. AY is supported by Israel Science Foundation, grant no.\ 1673/26. 
\\ 
Earlier versions of this work benefited from discussions with 
Maud Szusterman.
\\
{\bf AI use.} AI was used for proofreading results.  The main ideas are by the authors.  Discussions with an LLM were used to strengthen the result of Theorem \ref{thm:finite dim} to 
its current state, see Section \ref{scn:finite dim} for details.}

\numberwithin{equation}{section}

\begin{document}

\begin{abstract}
Grigorchuk's gap conjecture asserts that any finitely generated group
of small enough growth is actually virtually nilpotent (and thus of polynomial growth).  
For slightly smaller growth bounds than in the original gap conjecture, we reduce the conjecture to a weaker form.  Specifically, we show that for small enough growth, proving that such groups are actually of polynomial growth is equivalent to proving that they are virtually indicable. As an application, we complete and extend Grigorchuk's proposed reduction of the gap conjecture to just-infinite groups: for small enough growth, the conjecture is equivalent to the assertion that every just-infinite group of small enough growth is virtually indicable.

Our proof hinges on two novel ideas: 
The first is an extension of the Milnor-Wolf theorem.
The second is a new definition of a group invariant which serves as a type of ``dimension'' of the group.  We show that groups of small enough growth always have finite dimension.
These two results may also have independent interest.
\end{abstract}

\maketitle

\section{Introduction}

Gromov's theorem regarding groups of polynomial growth \cite{Gromov81} is widely considered 
a cornerstone of geometric group theory.  In that paper Gromov proved that any finitely generated group
of polynomial growth is virtually nilpotent.  The proof has two main stages to it.  The first is to show that in any 
finitely generated group of polynomial growth there is a finite index subgroup with a surjective homomorphism onto 
the additive group of integers. Such groups are called {\em virtually indicable}; see below in Section \ref{scn:notation}.
The second stage is an induction on the degree of polynomial growth showing that such groups must be virtually nilpotent. Subsequent proofs of Gromov's theorem by Kleiner \cite{kleiner10} and Ozawa \cite{ozawa18} consisted of the same two main stages; in each case the novelty was in the proof that groups of polynomial growth are virtually indicable.

Gromov's theorem was not the first result about growth of finitely generated groups.  Already in 1968 Milnor and Wolf considered 
the polynomial growth setting for solvable groups in \cite{Milnor68, Wolf68}, proving that any finitely generated
solvable group is either of exponential growth or virtually nilpotent.  (Finitely generated nilpotent groups 
were shown to have polynomial growth by Wolf in \cite{Wolf68}, 
and later Bass and Guivarc'h \cite{Bass72, Guivarch73} computed the exact 
degree of polynomial growth of a finitely generated nilpotent group.)
In the same year 1968, Milnor \cite[Problem 5603]{advancedproblems} asked if there exist finitely generated groups
that are not of exponential growth and not of polynomial growth (the so called groups of {\em intermediate growth}).
This was finally answered affirmatively by Grigorchuk \cite{Grigorchuk80, Grigorchuk84}.

Grigorchuk's constructions notwithstanding, it has long been known that combining Gromov's theorem with a compactness argument implies the existence of a ``gap'' above polynomial growth, that is \emph{some} superpolynomial function $f$ such that any group with growth slower than $f$ must in fact have polynomial growth \cite[Theorem~7.6]{vandenDriesWilkie}. Grigorchuk, Lubotzky and Mann showed that among residually nilpotent groups this gap is somewhat substantial: if such a group does not have polynomial growth then it must grow at least as fast as $f(n)=2^{\lfloor\sqrt{n}\rfloor}$ \cite[Theorem E2]{Anal.pro-p}.
Grigorchuk \cite{Grigorchuk90} conjectured that 
the same gap might hold for all groups;
see Conjecture \ref{conj:gap} 
for a precise statement.

One naive thought on how to attack Grigorchuk's gap conjecture would be to reproduce Gromov's strategy:
prove that any finitely generated group of small growth must be virtually indicable, and then use some 
sort of induction argument.  However, in Gromov's original proof the induction of the second stage is 
carried out over the degree of polynomial growth of the group, so polynomial growth is inherent to the argument,
and it is not straightforward to adapt it to non-polynomial small growth groups.

Our first main result, Theorem \ref{thm:small growth} below, is built on an alternative inductive procedure that works in principle for groups of small enough super-polynomial growth.
More precisely, this result shows that in order to prove the gap conjecture for small enough super-polynomial growth, it suffices to prove that any such group
is virtually indicable.
Note that any infinite finitely generated virtually nilpotent group is virtually indicable, so 
proving that any finitely generated group of small growth is virtually indicable 
is a necessary condition to prove the gap conjecture.
Theorem \ref{thm:small growth} shows that this is actually an equivalent condition, necessary 
and sufficient (for a small enough ``gap'').

Grigorchuk \cite{Grig14,Grig26} has proposed approaching the gap conjecture by reducing to the case of \emph{just-infinite} groups, that is infinite groups without infinite proper quotients. As a corollary of one of the main ingredients of Theorem \ref{thm:small growth}, and building on the results of \cite{Grig26}, we show that for groups with small enough growth such a reduction is indeed possible. Combining all of this leads to the following reduction of the gap conjecture, in which the meaning of ``small growth'' is quantified precisely in \eqref{eq:small growth}, below.
\vfill\pagebreak
\begin{cor}\label{cor:JI-reduction}
The following two statements are equivalent.
\begin{enumerate}
    \item Every group with small growth actually has polynomial growth.\label{JI1}
    \item Every just-infinite group with small growth is virtually indicable.\label{JI2}
\end{enumerate}
\end{cor}

The proof of this corollary is in Section \ref{scn:JI}.

Let us say that a group property $\Pp$ satisfies the \define{Milnor-Wolf alternative} if every finitely generated group in $\Pp$ has either polynomial or exponential growth. The classical results of Milnor-Wolf \cite{Milnor68, Wolf68} show that virtually solvable groups satisfy the Milnor-Wolf alternative, and linear groups satisfy the stronger {\em Tits alternative}. Our proof of Theorem \ref{thm:small growth} 
is based on a novel extension of
the Milnor-Wolf Theorem.
This is Theorem \ref{thm:MW extension} below, which proves under certain general conditions that a group property $\Pp$ satisfies the Milnor-Wolf alternative.

\section{Precise statement of main results} 

\label{scn:notation}

We now move to precisely state the main results.
For this we require some notation.

\subsection{Growth}

A \define{growth function} is a function $f : \N \to [0,\infty)$ which is monotone non-decreasing.
We define a relation $\preceq$ on growth functions by $f \preceq h$ if there exists a constant $C>0$ 
such that $f(n) \leq C h(\lceil C n \rceil) + C$ for all $n \in \N$.
We write $f \asymp h$ if $f \preceq h$ and $h \preceq f$, 
and we say that $f$ and $h$ are \define{equivalent} in such a case.
If $f \preceq h$ and $h \not\preceq f$ we write $f \prec h$.
It is easy to check that $\asymp$ is an equivalence relation on growth functions.

\begin{exm}
Let $p,q$ be two monotone non-decreasing non-negative polynomials.
Let $d$ be the degree of $p$ and $k$ be the degree of $q$.
Then $p \asymp (n \mapsto n^d)$.
Also, if $k>d$ then $p \prec q$.

All exponential functions $n \mapsto \alpha^n$ for $\alpha > 1$ are equivalent.

For $\alpha \in (0,1)$
let $f_\alpha(n) = \exp( n^\alpha )$ .
For $\beta > 1$ let $h_\beta(n) = \exp ( (\log n )^\beta )$.
Then, for any $0< \alpha < \alpha' < 1$ and any $1 < \beta < \beta'$,
$$ (n \mapsto n^d) \prec h_\beta \prec h_{\beta'} \prec
f_\alpha \prec f_{\alpha'} \prec (n \mapsto e^n) . $$
\end{exm}

For a finitely generated group $G$, and a finite symmetric generating set $S$,
one has a natural geometric structure given by the Cayley graph, which we denote by $\Gamma(G,S)$.
This is the graph whose vertices are the elements of the group $G$ and edges are pairs 
$\{x,xs\}$ where $x \in G$ and $s \in S$.  The ball of radius $r$ around $1$ in the graph $\Gamma(G,S)$
is denoted by $B_{G,S}(r)$, or by $B_S(r)$ when $G$ is clear from the context.  
We will also use the notation $|x|_S$ to denote the distance between $x$ and $1$ in the Cayley graph 
$\Gamma(G,S)$.  When the finite symmetric generating set $S$ is clear from the context we omit
the subscript $S$.

One can easily check that for two different Cayley graphs $\Gamma(G,S)$ and $\Gamma(G,T)$
(\ie two finite symmetric generating sets $S$ and $T$ for the group $G$) the functions $r \mapsto |B_S(r)|$
and $r \mapsto |B_T(r)|$ are equivalent.
Thus, we can define the \define{growth} of a finitely generated group $G$ to be the equivalence class
of the function $r \mapsto |B_S(r)|$, for an arbitrary finite symmetric generating set $S$ of $G$.

Another not difficult exercise is that if $H \leq G$ is a subgroup of finite index $[G:H] < \infty$ then 
$H$ is finitely generated and also $G$ and $H$ have the same growth.

Also, since a surjective homomorphism will map balls in a Cayley graph surjectively onto balls in
a Cayley graph of the quotient group, we have that the growth of $G/N$ is always bounded by the growth
of $G$.
Similarly, the growth of a finitely generated subgroup of $G$ is bounded by the growth of $G$.

\begin{exm}
The growth of $\Z^d$ can easily be seen to be equivalent to $(r \mapsto r^d)$.
In fact, every finitely generated nilpotent group has polynomial growth, as was shown by Wolf \cite{Wolf68}.
(See also the Bass-Guivarc'h formula \cite{Bass72, Guivarch73}.)

The growth of any finitely generated group is at most exponential.

The growth of the free group on $d>1$ elements is exponential.

There exist groups of growth strictly greater than polynomial and strictly less than exponential,
\eg Grigorchuk's group \cite{Grigorchuk80, Grigorchuk84}.
\end{exm}

Since any finitely generated group has growth $\preceq (r \mapsto e^r)$, we say that a group
has {\em sub-exponential growth} if it has growth $\prec (r \mapsto e^r)$, and we say that it has 
{\em exponential growth} if the growth is equivalent to the exponential $r \mapsto e^r$.

\begin{conj}[Grigorchuk's gap conjecture \cite{Grigorchuk90}]
\label{conj:gap}
Let $G$ be a finitely generated group.
Assume $G$ has growth $\prec (r \mapsto \exp ( \sqrt{r}) )$.

Then, $G$ actually has polynomial growth.
\end{conj}

The main results of this paper take a slightly more restrictive growth hypothesis than the gap conjecture, namely that there exists a finite symmetric generating set $S$ for $G$ such that
\begin{equation}\label{eq:small growth} \limsup_{r \to \infty} \frac{ ( \log \log |B_{G,S}(r) | )^5 \cdot \log \log r }{ \log r  } \le\eps,
\end{equation}
where $\eps>0$ is the universal constant coming from Theorem \ref{thm:finite dim redone}, below.

In particular, if the growth of $G$ is $\preceq ( r \mapsto \exp ( \log^a r ))$ for some $a > 1$ then $G$ satisfies \eqref{eq:small growth}.

For comparison, the gap conjecture 
(Conjecture \ref{conj:gap}) 
asserts that a group satisfying
$$\limsup_{r \to \infty} \frac{\log \log |B_{G,S}(r) |}{\log r}<\frac12$$ should have polynomial growth. 
So a weaker form of the gap conjecture would be to conjecture that any group satisfying \eqref{eq:small growth} is actually of polynomial growth.

\begin{conj}[Weak gap conjecture]
\label{conj:weak gap}
Any group $G$ with a finite symmetric generating set $S$ satisfying \eqref{eq:small growth} is of polynomial growth.
\end{conj}

For the remainder of this paper we shall refer to a group $G$ admitting a finite symmetric generating set $S$ satisfying \eqref{eq:small growth} as a \define{group of small growth}. Let us emphasize though that we have no particular reason to think that the hypothesis \eqref{eq:small growth} is optimal for our results.

Note that the left-hand side of \eqref{eq:small growth} is non-decreasing with respect to $\preceq$, because $\log\log(Cf+C)\sim\log\log f$ as $f\to\infty$, while $\log\lceil Cr\rceil\sim\log r$ and $\log\log\lceil Cr\rceil\sim\log\log r$ as $r\to\infty$. In particular \eqref{eq:small growth} does not depend on the choice of $S$, and finitely generated subgroups and quotients of groups of small growth have small growth.

\subsection{Virtual properties}

A group property is a class of groups closed under isomorphism.
For example, abelian groups, nilpotent groups, solvable groups, amenable groups,
free groups, and many others.
For a group property $\Pp$ we write $G \in \Pp$ to indicate that $G$ has the property $\Pp$.
Sometimes we say that $G$ {\em is} $\Pp$ or {\em has (property)} $\Pp$.
If every group that has property $\Pp$ also has property $\mathcal{Q}$, 
we write $\Pp \subset \mathcal{Q}$.

If $\Pp$ is a group property, then there is a corresponding ``larger'' property
of being {\em virtually} $\Pp$.  

\begin{dfn}
Let $\Pp$ be a group property.

A group $G$ is \define{virtually $\Pp$} if there exists a finite index subgroup $H \leq G$,
$[G:H] < \infty$ such that $H \in \Pp$.

We denote by $\vir \Pp$ the property of being virtually $\Pp$.
\end{dfn}

Obviously, $\Pp \subset \vir \Pp$.  Sometimes these may be equal.
For example, if $\Pp$ is the property of having a certain growth, then $\vir\Pp = \Pp$,
because growth is invariant to passing to finite index.
However, if $\Pp$ is the property of being abelian, then $\vir \Pp$ is strictly larger than $\Pp$,
since there are virtually abelian groups which are not abelian.



\begin{dfn}
A group $G$ is \define{indicable} if there exists a surjective homomorphism
from $G$ onto the additive group $\Z$ of integers.
\end{dfn}

It is quite simple to prove that for a finitely generated group, 
$G$ is indicable if and only if $G/[G,G]$ is infinite.

\subsection{Main result}

Our first result is a reduction of the gap conjecture for small-growth groups
to proving that such groups are virtually indicable.
In terms of the description of Gromov's theorem above, this amounts to 
replacing the second stage (the induction), leaving only the proof of the first stage
to be shown for groups of small growth.

\begin{thm} \label{thm:small growth}
Assume that any infinite group of small growth is virtually indicable.

Then, any group of small growth is virtually nilpotent (and thus actually of polynomial growth).
\end{thm}

To sketch the proof, we show in Section \ref{scn:small growth} 
that a certain group invariant, $\dim(G)$, defined in Definition \ref{dfn:dim},
can be used for an induction procedure, so $\dim(G)$ is a ``dimension'' of sorts, see Definition \ref{dfn:dimension}.
Theorem \ref{thm:finite dim} states that 
any group of small growth has a finite ``dimension'' $\dim(G) < \infty$.

Of course,
if the gap conjecture (Conjecture \ref{conj:gap}) is true, 
then any group of small growth is actually of polynomial growth,
and the statement of Theorem
\ref{thm:small growth} 
is trivial.

\begin{conj} \label{conj:even weaker gap}
Any infinite group of small growth is virtually indicable.
\end{conj}

As explained above, 
Conjecture \ref{conj:even weaker gap} is logically implied by
Conjecture \ref{conj:weak gap} (and this latter conjecture is a weaker form of the gap conjecture, Conjecture \ref{conj:gap}), because any infinite finitely generated nilpotent group is indicable.
Theorem \ref{thm:small growth} implies that Conjectures 
\ref{conj:weak gap} and \ref{conj:even weaker gap} 
are actually equivalent.

\section{Dimension of a group}

\subsection{Dimension}

A \define{group invariant} is a quantity assigned to a group 
which is identical for isomorphic groups. In this section we introduce a class of group invariants designed to serve as possible induction parameters in proofs of Gromov-type theorems. We call these invariants \emph{dimensions}.

\begin{dfn} \label{dfn:dimension}
A \define{dimension} is a group invariant $D$, defined on finitely generated groups, with the following properties.
\begin{itemize}
\item $0 \leq D(G) \leq \infty$ for all groups $G$ (note that $D(G)$ may be infinite).
\item If $H \leq G$, $[G:H] < \infty$ then $D(G) = D(H)$.
\item If $N \lhd G$ then $D(G/N) \leq D(G)$.
\item If $G = \Z \ltimes N$ with $N$ finitely generated then $D(G) \geq D(N) +1$.
\item If $G$ is finitely generated of exponential growth then $D(G) = \infty$.
\end{itemize}
\end{dfn}

\begin{exm}[Hirsch dimension]
A \define{Hirsch chain} in a group $G$ is a finite sequence of subgroups $H_0 \rhd \cdots \rhd H_n$
with $[G:H_0] < \infty$ and $H_j / H_{j+1} \cong \Z$ for all $0 \leq j < n$.
$n$ above is called the \define{length} of the Hirsch chain.

As an example of a dimension define $h(G)=\infty$ if $G$ has exponential growth,
and for $G$ of sub-exponential growth define $h(G)$ to be the supremum 
over all $n \in \N$ such that there is some Hirsch chain in $G$ of length $n$.

$h(G)$ satisfies the axioms of a dimension:

Let $G$ be a sub-exponential growth group.

Let $(H_j)_{j=0}^n$ be a Hirsch chain in $G$.
If $H \leq G$, $[G:H] < \infty$, is a subgroup of finite index then consider $\tilde H_j : = H_j \cap H$.
Since any finite index subgroup of $\Z$ is isomorphic to $\Z$, we have that $\tilde H_j / \tilde H_{j+1} \cong \Z$.
This shows that $h(G) \leq h(H)$.  
Since any finite index subgroup of $H$ is a finite index subgroup of $G$, the other inequality 
$h(H) \leq h(G)$ is immediate.

Now, for $N \lhd G$ let $\pi: G \to \pi(G) = G/N$ be the canonical homomorphism with $\ker \pi = N$.
Let $(H_j)_{j=0}^n$ be a Hirsch chain in $G/N$.
Then it is easily verified that $(\pi^{-1}(H_j) )_{j=0}^n$ is a Hirsch chain in $G$.
So $h(G) \geq h(G/N)$.

Finally, assume that $G = \IP{a} \ltimes N$ where $\IP{a}$ is an infinite cyclic group and $a$ acts on $N$ via an automorphism.
A theorem of Rosset \cite{Rosset76} tells us that $N$ is finitely generated, because $G$ is sub-exponential and 
$G/N$ is solvable (in fact abelian in this case).
Let $(H_j)_{j=0}^n$ be a Hirsch chain in $N$.
Since $[N:H_0] < \infty$, and since the set of all subgroups of $N$ of index $[N:H_0]$ is a finite set
(see \eg \cite[Theorem 1.5.12]{HFbook}), there exists some $k>0$ such that $a^k(H_0) = H_0$.
Thus, identifying $N$ and $H_j$ with the corresponding subgroups of $G$, we have that 
$\IP{ H_0 , a^k } \rhd H_0 \rhd \cdots \rhd H_n$ forms a Hirsch chain in $G$.
Thus, $h(G) \geq 1 + h(N)$.

This proves that $h(G)$ is a dimension.

Note that for finitely generated $G$ of sub-exponential growth, we have that $h(G)>0$ if and only if $G$ is virtually indicable.

We will call $h(G)$ the \define{Hirsch dimension} of $G$.
\end{exm}

The example of the Hirsch dimension of $G$ is important, because in a certain sense it is the smallest 
possible dimension.

\begin{prop} \label{prop:minimal dimension}
Let $D$ be a dimension.
Then, for any finitely generated group $G$ we have $D(G) \geq h(G)$.
\end{prop}

\begin{proof}
We may assume without loss of generality that $G$ is of sub-exponential growth.
Let $(H_j)_{j=0}^n$ be a Hirsch chain in $G$.
Then, $D(G) = D(H_0)$.  Using Rosset's theorem \cite{Rosset76} all $H_j$ are finitely generated.
For any $0 \leq j < n$ we have $D(H_j) \geq 1+ D(H_{j+1})$.
Thus, $D(G) \geq n + D(H_n) \geq n$.

A supremum over all Hirsch chains completes the proof.
\end{proof}

\begin{rem}
\label{rem:Hirsch length}
Recall that a group $G$ is \define{virtually polycyclic} 
if and only if
it admits a Hirsch chain $(H_j)_{j=0}^n$ such that
$H_n = \{1\}$.

The \define{Hirsch length} of a virtually polycyclic group $G$,
denoted by $\tilde h(G)$, is the length of any such Hirsch chain.
It is a standard fact that this is a well defined quantity (independent of the choice of specific chain).

It is well known (and not difficult to prove) that finitely
generated virtually nilpotent groups are virtually polycyclic.

Some other standard facts are that all subgroups of a virtually
polycyclic group are finitely generated, and that the Hirsch
length is invariant under passing to finite index subgroups.
Also, for any virtually polycyclic group $G$ and any
$N \lhd G$ we have
$$ \tilde h(G) = \tilde h(G/N) + \tilde h(N) . $$

Finally, for virtually polycyclic groups of sub-exponential
growth the Hirsch length and the Hirsch dimension coincide.

Indeed, by definition $\tilde h(G) \leq h(G)$.
On the other hand, if $(H_j)_{j=0}^n$ is any Hirsch chain in $G$,
then
$$ \tilde h(G) = \tilde h(H_0) = \tilde h(H_0/H_1) + \tilde h(H_1)
= \cdots = n + \tilde h(H_n) \geq n . $$
Taking a supremum over all Hirsch chains in $G$ gives
$h(G) \leq \tilde h(G)$.
\end{rem}

Another example of a dimension is given in the following definition.

Let $N$ be a finitely generated virtually nilpotent group.
$N$ has polynomial growth by Wolf \cite{Wolf68}
(see also the Bass-Guivarc'h formula \cite{Bass72, Guivarch73}).
Let $d(N)$ denote the degree of the polynomial governing the growth.

\begin{dfn} \label{dfn:dim}
For a finitely generated group of sub-exponential growth define
$$ \dim(G) = \sup \{ d(G/K) \ : \ K \lhd G \ , \ G/K  \textrm{ is virtually nilpotent } \} , $$

For all other $G$ define $\dim(G) = \infty$.
\end{dfn}

We will prove in Section \ref{scn:small growth} that this is indeed a dimension.
One may show that $h(G) \leq \dim(G) \leq 1+ \binom{h(G)}{2}$, but we will not require this.

\begin{thm} \label{thm:finite dim}
For any group $G$ of small growth we have $\dim(G) < \infty$. 
\end{thm}

This theorem is proved in Section \ref{scn:finite dim}.
It follows directly from Theorem \ref{thm:finite dim redone}.

\subsection{Co-$\Z$ properties}

We now focus on group properties which are inherited by finite index normal subgroups 
and also by co-cyclic subgroups.

\begin{dfn}
A group property $\Pp$ is said to be \define{co-$\Z$} if for any $G \in \Pp$ and any $N \lhd G$
we have that $N \in \Pp$ under any one of the following conditions:
\begin{itemize}
\item $G/N$ finite.
\item $G/N \cong \Z$ and $N$ is infinite and finitely generated.
\end{itemize}
\end{dfn}

As an example, consider the property $\Pp$ of a group being virtually solvable.
Subgroups of virtually solvable groups are virtually solvable,
so this property $\Pp$ is co-$\Z$ (and even much more).

The Milnor-Wolf Theorem \cite{Milnor68, Wolf68} asserts that any virtually solvable group is either 
of exponential growth or virtually nilpotent (and thus, by Gromov, of polynomial growth).
Our main result, Theorem \ref{thm:small growth}, will follow from the following extension 
of the Milnor-Wolf Theorem. 

\vfill\pagebreak

\begin{thm}
\label{thm:MW extension}
Let $\Pp$ be a co-$\Z$ property.
Let $D$ be a dimension.  

Assume that for any infinite, finitely generated $G \in \Pp$ we have that $D(G) < \infty$ and $G$ is virtually indicable.

Then, any finitely generated group in $\Pp$ is virtually nilpotent.
\end{thm}

For example, let $\Pp$ be the property of being finitely generated virtually solvable with 
$D(G) < \infty$ for some dimension $D$.  
Any infinite $G \in \Pp$ is virtually indicable.
So any such group must be virtually nilpotent.

We remark that if $G \in \Pp$ is infinite, then $D(G)<\infty$ implies that $G$ has sub-exponential growth. 
The Milnor-Wolf Theorem \cite{Milnor68, Wolf68} asserts that a virtually solvable group of sub-exponential growth 
is virtually nilpotent. So Theorem \ref{thm:MW extension} just becomes the Milnor-Wolf Theorem in this case.
Let us stress here that the proof of Theorem \ref{thm:MW extension} requires the Milnor-Wolf Theorem,
so this is an extension of that theorem, not a new proof.

By choosing the group property $\Pp$ wisely, we obtain a proof of Theorem \ref{thm:small growth}
using Theorem \ref{thm:MW extension}. This is done in the following Section \ref{scn:small growth}.

Theorem \ref{thm:MW extension} itself is proved in Section \ref{scn:proof of dimension thm}.

\section{Proof of Theorem \ref{thm:small growth}}

\label{scn:small growth}

Let $G$ be a finitely generated group. If $G$ has polynomial growth, denote by $d(G)$ the degree of that polynomial growth; if $G$ does not have polynomial growth, write $d(G)=\infty$.
We denote by $\nil$ the group property of finitely generated nilpotent groups. Then $d(G) < \infty$ if and only if $G \in \vir \nil$ by \cite{Wolf68} and Gromov's theorem \cite{Gromov81}. Note that $d(G)=0$ if and only if $G$ is finite. $d$ is a dimension (see \eg \cite[Exercise 8.19]{HFbook}).

Recall that for a finitely generated group of sub-exponential growth we define
$$ \dim(G) = \sup \{ d(G/K) \ : \ K \lhd G \ , \ G/K \in \vir\nil \}  $$
(Definition \ref{dfn:dim}).

Note that $\dim(G) \in \N \cup \{\infty\}$ (the trivial group $\{1\}$ has $d(\{1\})=0$, 
so the set defining $\dim (G)$ is not empty).

Recall that a subgroup $K \leq G$ is called a \define{characteristic} subgroup of $G$ if 
for any $\vphi \in \Aut(G)$ we have $\vphi(K) = K$.
This is denoted $K \chr G$.
Of course any $K \chr G$ is also a normal subgroup $K \lhd G$.
An important property of characteristic subgroups is that if $K \chr H \lhd G$ then $K \lhd G$.

One example of a characteristic subgroup comes from the {\em descending central series}.
We use the notation $\gamma_1 G = G$ and $\gamma_{n+1} G = [G, \gamma_n G]$.
A group $G$ is nilpotent if and only if $\gamma_{n+1} G = \{1\}$ for some $n$; the smallest such $n$ is called the \define{nilpotent step} (or \define{class}) of $G$.
It is simple to verify that each $\gamma_n G$ is a characteristic subgroup of $G$.

\begin{lem}
Let $G$ be a finitely generated group of sub-exponential growth.

We have that 
$$ \dim(G) =  \sup \{ d(G/K) \ : \ K \chr G \ , \ G/K \in \vir\nil \} . $$
\end{lem}

\begin{proof}
Let $D =  \sup \{ d(G/K) \ : \ K \chr G \ , \ G/K \in \vir\nil \}$.
Since the supremum defining $D$ is over a smaller set of subgroups than the one defining $\dim(G)$,
we have that $D \leq \dim(G)$.  So it suffices to prove the other direction.

Let $K \lhd G$ be such that $G/K$ is virtually nilpotent.  
Let $\pi : G \to G/K$ be the canonical surjective homomorphism with $\ker \pi = K$.
Since $G/K$ is virtually nilpotent, 
there is some finite index subgroup $K \lhd H \leq G$, $[G:H] < \infty$, such that $H/K$ is nilpotent.
By intersecting all of the finitely many subgroups of $G$ of index $[G:H]$, 
we arrive at a finite index subgroup $\tilde H \chr G$, $[G: \tilde H] < \infty$.
Since $\tilde H \leq H$, we have that $\pi(\tilde H)$ is a finite index subgroup of the nilpotent group $\pi(H)$.
Therefore, $\gamma_n \pi(\tilde H) = \{1\}$ for some $n$.
It is not difficult to verify that $\gamma_n \pi(\tilde H) = \pi(\gamma_n \tilde H)$ (for any group and homomorphism).
Therefore, $\gamma_n \tilde H \lhd K$.  
Since $\gamma_n \tilde H$ is a characteristic subgroup of $G$ it is also normal in $G$. 
We have $(G/\gamma_n \tilde H) / (K / \gamma_n \tilde H) \cong G/K$, that is, $G/K$ is a quotient of $G/ \gamma_n \tilde H$.
Using again that $\gamma_n \tilde H \chr G$, we conclude that $d(G/K) \leq d(G/\gamma_n \tilde H) \leq D$.
A supremum of all $K \lhd G$ such that $G/K$ is virtually nilpotent concludes the proof.
\end{proof}

\begin{lem}
Let $G$ be a finitely generated group and $H \lhd G$, $[G:H] < \infty$, a  normal subgroup of finite index.
Then, $\dim(G) = \dim(H)$.
\end{lem}

\begin{proof}
Let $K \chr H$ be such that $H/K$ is virtually nilpotent.
Since $[G/K : H/K] < \infty$, also $G/K$ is virtually nilpotent, and $d(H/K) = d(G/K) \leq \dim(G)$.
Taking a supremum over all $K \chr H$ be such that $H/K$ is virtually nilpotent we have $\dim(H) \leq \dim(G)$.

Also, if $K \lhd G$ is such that $G/K$ is virtually nilpotent, then $H / (H \cap K)$ is a finite index subgroup of 
$G/K$, so $d(G/K) = d(H / (H \cap K)) \leq \dim(H)$.
Taking a supremum of $K \lhd G$ such that $G/K$ is virtually nilpotent proves that $\dim(G) \leq \dim(H)$ 
and completes the proof.
\end{proof}

\begin{lem}
Let $G$ be a finitely generated group and assume that $G = \Z \ltimes N$ for some $\Z$-action
on a group $N$.  Assume that $G$ has sub-exponential growth.  
Then, $N$ is finitely generated with $\dim(N) \leq \dim(G) - 1$.
\end{lem}

\begin{proof}
Let $\vphi \in \Aut(N)$ be the automorphism such that $G = \Z \ltimes_\vphi N$.
By a slight abuse of notation, for a subgroup $K \leq N$, we identify $K$ with $\{0\} \ltimes K \leq \{0\} \ltimes N \lhd G$.

A theorem of Rosset \cite{Rosset76} tells us that since $G/N \cong \Z$ and $G$ is of sub-exponential growth, 
then $N$ is finitely generated.

Now, let $K \chr N$ such that $N/K$ is virtually nilpotent.  Since $K$ is characteristic in $N$, 
we have that $\vphi(K) = K$.  Therefore,  $\vphi$ induces an automorphism $\bar \vphi \in \Aut(N/K)$.
Since $K \chr N \lhd G$ we have that $K \lhd G$.
It is now not difficult to verify that $G/K \cong \Z \ltimes (N/K) : = \Z \ltimes_{\bar \vphi} (N/K)$
(the isomorphism given by $K(z,n) \mapsto (z,Kn)$ for $z \in \Z$ and $n \in N$).
Now, $N/K$ is virtually nilpotent, so $\Z \ltimes (N/K)$ is virtually solvable.  Since $G$ has sub-exponential growth,
so does the virtually solvable group $G/K \cong \Z \ltimes (N/K)$.  The Milnor-Wolf Theorem \cite{Milnor68, Wolf68} 
implies that $G/K$ is virtually nilpotent.  We conclude that
$$ \dim(G) \geq d(G/K) = d ( \Z \ltimes (N/K) ) \geq d(N/K) + 1 . $$
Taking a supremum over all $K \chr N$ such that $N/K$ is virtually nilpotent, we conclude that $\dim(G) \geq \dim(N)+1$.
\end{proof}

Combining all the above lemmas, we have shown that the quantity $\dim(G)$ is a dimension.
Indeed, if $H \leq G$ has finite index, choose a finite-index subgroup $H_0 \leq H$ that is normal in $G$; then $\dim(G) = \dim(H_0) = \dim(H)$ by the second lemma. Also $\dim(G/N) \leq \dim(G)$, because every quotient of $G/N$ is a quotient of $G$.

Theorem \ref{thm:finite dim} states that for any group of small 
growth this dimension is finite.

We can now use Theorem \ref{thm:MW extension} to prove Theorem \ref{thm:small growth}.

\begin{proof}[Proof of Theorem \ref{thm:small growth}]
Let $\Pp$ be the property of a group being finitely generated of small growth.
Since finitely generated subgroups of groups of small growth have small growth (see Section \ref{scn:notation}), $\Pp$ is a co-$\Z$ property.

We consider the dimension given by $\dim (G)$.

Theorem \ref{thm:finite dim} tells us that $\dim(G) < \infty$ for any $G \in \Pp$.
Under the assumption of Theorem \ref{thm:small growth}, any infinite $G \in \Pp$ is virtually indicable.

We may now apply Theorem \ref{thm:MW extension} to obtain that any $G \in \Pp$ is virtually nilpotent.
\end{proof}

The obvious open question at this point is whether 
Theorem \ref{thm:finite dim} can be strengthened.

\begin{ques}
Let $G$ be a finitely generated group with $\dim(G) = \infty$.

Does there exist some $\alpha>0$ such that $G$ has growth $\succeq (r \mapsto e^{r^{\alpha}})$?
Perhaps for any $0< \alpha < \tfrac12$? Or even $\alpha=\tfrac12$?
\end{ques}

\section{Proof of Theorem \ref{thm:MW extension}} 

\label{scn:proof of dimension thm}

The proof of Theorem \ref{thm:MW extension} is by induction on the dimension $\lceil D(G) \rceil$.

Suppose $D(G) = 0$ for $G \in \Pp$.
If $G$ were infinite, then by assumption it would be virtually indicable, implying that $h(G)>0$, contradicting Proposition \ref{prop:minimal dimension}.
So it must be that $G$ is finite, and therefore, virtually nilpotent (in fact, virtually trivial).
This is the base case.

Now assume that $G \in \Pp$ is finitely generated with $D(G)>0$.
If $G$ is finite there is nothing to prove. Otherwise, by assumption, $G$ is virtually indicable.   So there is a finite index subgroup $H \lhd G$, $[G:H] < \infty$ with 
$H = \Z \ltimes N$.  Since $\Pp$ is a co-$\Z$ property, $H \in \Pp$.

Since $D(H) = D(G) < \infty$, it must be that $H$ has sub-exponential growth.
By Rosset's theorem \cite{Rosset76}, $N$ is finitely generated.

If $N$ is finite, then $H$ is virtually $\Z$, and therefore so is $G$.
(We use here that finite-by-$\Z$ is $\Z$-by-finite, see \eg \cite[Exercise 8.21]{HFbook}.)

If $N$ is infinite, then $N \in \Pp$ because $\Pp$ is a co-$\Z$ property. 
Also, $D(N) + 1 \leq D(H)=D(G)$.  
So by induction $N$ is virtually nilpotent.
As $H = \Z \ltimes N$ has sub-exponential growth, $H$ is virtually nilpotent 
by the Milnor-Wolf Theorem \cite{Milnor68, Wolf68}.
Hence $G$ is virtually nilpotent as well.
This completes the induction.

\qed

\section{Finite dimension for small growth}

\label{scn:finite dim}

In this section we prove Theorem \ref{thm:finite dim}.

\subsection{Proof overview}

The proof is conducted via a series of lemmas.
Originally we had a much shorter proof of a weaker growth
bound for groups of infinite dimension.  
The current improved bound in Theorem \ref{thm:finite dim} 
was obtained through substantial discussions with AI.  
Therefore, we start with a description of the proof method, 
and what the AI input was.

\begin{itemize}

\item We are dealing with a group $G$ with $\dim(G) = \infty$.
Thus, $G$ admits quotients $G/K$ with arbitrarily large polynomial 
growth. 
The difficulty is that the index of the implicit torsion-free nilpotent subgroup can grow larger and larger, in effect ``diluting'' the influence of the growth of the quotient 
on the growth in the original generators.

For this reason, we are searching for a way to find 
``short'' generators for subgroups that may have a large index.

That is, in a Cayley graph of $G$, 
and some $[G:N] < \infty$, $N \lhd G$ nilpotent, 
find a concrete radius $r$ so that a generating set for $N$ is contained in the ball of radius $r$.

\item
Originally, the idea was to use the fact that $F=G/N$ is a linear group to obtain bounds on the radius $r$
using the exponent of $F$, rather than $|F| = [G:N]$.
With a relatively short argument this provided 
a bound of $(r \mapsto \log^2 r)$ on the growth of $G$,
without AI assistance.

\item Next, a further idea was then to consider the composition series of $F$ and increment the 
radii going through the simple factors of the series.
Since $F$ is linear, 
these simple factors are simple quotients of finite linear groups.

\item When asked for papers regarding diameters of finite simple groups AI pointed out that \cite{EMST26} may be relevant. 
Going through their paper, it became apparent that (transitive) subgroups of $S_n$
would be more relevant than linear groups, enabling the use of a result of Helfgott \& Seress \cite{HS14}.

\item In the attempt to arrive at transitive subgroups of $S_n$,
AI referred to a result of Nikolov \& Pyber \cite{NP11} 
which takes finite linear groups and embeds them into 
$S_n$, with a concrete bound on $n$.

See Section \ref{scn:finite semi-simple}.

\item At this point, the bottleneck was the length of the composition series of $F$.

Discussing this with AI, it suggested to consider the {\em RS-series} 
(from \cite{KS15}) instead of the composition series. 
The length of the RS-series for linear groups 
can be controlled efficiently by \cite{FLP19}.

This was a substantial contribution by AI.

See Section \ref{scn:RS}.

\item The problem at this stage was that the RS-series 
has solvable and semi-simple factors, not just simple factors.
The diameter of the semi-simple factors could be dealt with by adapting 
\cite{EMST26}.
AI referred to \cite{Dona22} for a simpler and direct approach.

See Section \ref{scn:finite semi-simple}.

\item Regarding the solvable factors of the RS-series, 
the problem reduces to finding a concrete radius $r$ in a Cayley graph of $G$, 
such that the ball of radius $r$ contains generators for 
the commutator subgroup $[G,G]$.
This is straightforward.   
Such an argument also enabled bounding balls 
in the original Cayley graph by their intersection with $[G,G]$.
Lifting this from abelian factors to solvable factors
is not difficult, by induction for instance.

See Section \ref{scn:solvable groups}.

\item 
The main bound we provide on growth of virtually nilpotent
groups is in Lemma \ref{lem:RS growth lower bound}.

\end{itemize}

We now move to the actual proof itself.

\subsection{RS-series}

\label{scn:RS}

A \define{semi-simple} group is a direct product of finite non-abelian simple groups.

A \define{normal series} in a group $G$ is a series $\{1\} \lhd G_m \lhd \cdots \lhd G_1 \lhd G_0 = G$.
The \define{factors} of the series are the groups $G_j / G_{j+1}$.

Consider all possible normal series of a group, such that the factors are all either solvable or semi-simple.
Any finite group $F$ has at least one such series.
Let $\lambda(F)$ be the smallest number of semi-simple factors when going over all possible such series.
$\lambda(F)$ is called the \define{non-solvable length} of $F$ (see \cite{KS15}).

For a finite group $F$ of non-solvable length $\lambda(F)$ there is a canonical construction of a normal series,
$$ \{1\} = Q_{\lambda+1} \lhd R_\lambda \lhd \cdots \lhd R_1 \lhd Q_1 \lhd R_{0} = F $$
called the \define{RS-series}, 
such that 
\begin{itemize}
\item $R_j$ and $Q_{j+1}$ are all characteristic subgroups of $F$ for $0 \leq j \leq \lambda$.
\item $\lambda = \lambda(F)$.
\item $Q_j / R_{j}$ is semi-simple for all $1 \leq j \leq \lambda$.
\item $R_{j} / Q_{j+1}$ is solvable for all $0 \leq j \leq \lambda$.
\end{itemize}
(It may be the case that $R_{j} = Q_{j+1}$ for some of the $j$.)

For a finite group $F$ with non-solvable length $\lambda= \lambda(F)$, 
an \define{RS-witness} is a normal series 
$$ \{1\} = Q_{\lambda+1} \lhd R_\lambda \lhd \cdots \lhd R_1 \lhd Q_1 \lhd R_{0} = F $$
such that
\begin{itemize}
\item $R_j$ and $Q_{j+1}$ are all normal subgroups of $F$ for $0 \leq j \leq \lambda$.
\item $Q_j / R_{j}$ is semi-simple for all $1 \leq j \leq \lambda$.
\item $R_{j} / Q_{j+1}$ is solvable for all $0 \leq j \leq \lambda$.
\end{itemize}
The RS-series is an RS-witness, so there always exists at least one 
RS-witness, but there may be more than one.

In Theorem 5.9 of \cite{FLP19} they prove that 
$\lambda(F) \leq 1+ \lfloor \log_5(k/2) \rfloor$
for any finite $F \leq \mathsf{GL}(k,\C)$, $k \geq 2$.
(If $k=1$ then $F$ is abelian and $\lambda(F) = 0$.)

\subsection{Finite semi-simple groups}
\label{scn:finite semi-simple}

$S_n$ denotes the symmetric group on $\{1,\ldots, n\}$.

For a finite group $F$ we denote by $\diam(F)$ the maximum, over all symmetric generating sets $X$ of $F$, of the diameter of the Cayley graph $\Gamma(F,X)$.
Note that $\diam(F/N) \leq \diam(F)$ for every $N \lhd F$: if $X$ is a symmetric generating set of $F/N$, then the preimage in $F$ of $X \cup \{1\}$ is a symmetric generating set of $F$, whose Cayley graph has diameter at least that of $\Gamma(F/N,X)$.

A subgroup $T \leq S_n$ is \define{transitive} if it acts transitively on $\{1,\ldots, n\}$;
that is, if for any $i,j \in \{1,\ldots,n\}$ there is some $t \in T$ such that $t(i)=j$.

The following is Theorem 4 in \cite{NP11}.

\begin{thm} \label{thm:NP thm}
Let $F \leq \mathsf{GL}(k,\C)$ be a finite linear group.
Then, there exists an abelian normal subgroup $K \lhd F$ such that $F/K$ 
embeds into $S_n$ (the symmetric group on $n$ elements), for $n \leq {10}^{10} k^2$.
\end{thm}

We now adapt an argument from the proof of Lemma 7.2 in \cite{EMST26}.

\begin{lem} \label{lem:Q->T is transitive}
Let $Q \leq \mathsf{GL}(k,\C)$ be a finite linear group. 
Assume that $\pi : Q \to T$ is a surjective homomorphism, where $T$ is a simple non-abelian group.

Then, $T$ embeds as a transitive subgroup of $S_n$, for some $n \leq {10}^{10} k^2$.
\end{lem}

\begin{proof}
By Theorem \ref{thm:NP thm}, there is some abelian $K \lhd Q$ such that $Q/K$ embeds
into $S_m$ for $m \leq {10}^{10} k^2$.
$\pi(K)$ is an abelian normal subgroup of the simple non-abelian group $T$, so $\pi(K)$ must be trivial.
Thus, there is some $H \leq S_m$ such that $H \cong Q/K$ and hence there is some surjective
homomorphism $\phi: H \to T$.

Consider the set $\mathcal{H} = \{ M \leq H \ : \ \phi(M) = T \}$.
Because $H$ is finite, there is some $M \in \mathcal{H}$ of minimal order. 
Fix one such subgroup $M$.
Note that if $N$ is a strict subgroup of $M$ then $\phi(N) \neq T$.

Since $M$ is not trivial (because $\phi(M) = T$) there is some $j \in \{1,\ldots, m\}$ 
and some $x \in M$ such that $x(j) \neq j$.  Thus, $N : = \mathsf{stab}(j) = \{ y \in M \ : \ y(j)=j \}$
is a strict subgroup of $M$ and hence $\phi(N) \neq T$.
Also, by the orbit-stabilizer theorem, $n : = [T: \phi(N)] \leq [M : N] = \# \{ x(j) \ : \ x \in M \} \leq m$.

Consider $T$ acting on $T/ \phi(N)$.  This is obviously a transitive action.
The kernel of this action is a strict normal subgroup of $T$, so must be trivial.
This embeds $T$ into the permutations of the cosets of $\phi(N)$, of which there are 
$n \leq m \leq {10}^{10} k^2$.
\end{proof}

\begin{lem}
\label{lem:diam semi-simple}
There exists a universal constant $C>0$ such that the following holds.
Let $R \lhd Q \leq \mathsf{GL}(k,\C)$ be finite linear groups such that $Q/R$ is semi-simple.

Then, 
$$ \log \diam(Q/R) \leq C \log^4 (k+2) \cdot \log\log (k+2) . $$
\end{lem}

\begin{proof}
Write $Q/R = T_1 \times \cdots \times T_r$ for non-abelian simple groups $T_1, \ldots, T_r$.

Theorem 1.1 in \cite{Dona22} implies that 
$$ \diam(Q/R) < C \cdot r^3 \cdot \max_j \log_2 |T_j| \cdot \max_j \diam(T_j)  $$
for some universal constant $C>0$.
Theorem \ref{thm:NP thm} tells us that there is some abelian $K \lhd Q$ such that $Q/K$ embeds into $S_n$
for some $n \leq {10}^{10} k^2$.
Since $Q/R$ is semi-simple, and since the image of $K$ in $Q/R$ is an abelian normal subgroup, 
this image must be trivial.
Thus, $|Q/R| \leq n!$.

Since $|T_j| \geq 60$ for any $j$, we have that 
$$ r \cdot \log_2 60 \leq \sum_{j=1}^r \log_2 |T_j| \leq \log_2 |Q/R| \leq n \log_2 n . $$
Specifically, 
$$ \max_j \log_2 |T_j| \leq n \log_2 n \AND r \leq n \log_{60} n . $$

For each $1 \leq j \leq r$, since $T_j$ is a quotient of $Q$, by Lemma \ref{lem:Q->T is transitive}
we know that $T_j$ embeds as a transitive subgroup of $S_m$ for some $m \leq {10}^{10} k^2$.
Corollary 1.2 of \cite{HS14} bounds the diameter of transitive subgroups of $S_m$ by 
$$ \log \diam(T_j) \leq C \log^4 m \cdot \log \log m $$
for some universal constant $C>0$.

Combining all the above, there is some universal constant $C>0$ such that 
\begin{align*}
\log \diam(Q/R) & < \log C + 3 \log r + \max_j \log \log_2 |T_j| + \max_j \log \diam(T_j) \\
& \leq \log C + 3 \log n + 3 \log \log_{60} n + \log n + \log \log_2 n + C \log^4 m \cdot \log \log m ,
\end{align*} 
which is the required bound since $m , n \leq {10}^{10} k^2$.
\end{proof}

\subsection{Solvable groups}
\label{scn:solvable groups}

For a solvable group $G$ the \define{derived length} (or \define{solvable step}) is 
the minimal $\ell$ such that $G^{(\ell)} = \{1\}$, where $G^{(0)} = G$ and $G^{(j+1)} = [G^{(j)}, G^{(j)}]$.
(So abelian groups have derived length $1$.)
We denote the derived length of a solvable group $G$ by $\ell(G)$.

Theorem 8 in \cite{Glasby} states the following.

\begin{thm}[Glasby's bound]
\label{thm:Glasby}
Let $F$ be a non-trivial finite solvable group.
Decompose the order of $F$ into distinct prime powers:
$$ |F| = p_1^{k_1} \cdots p_r^{k_r} $$ 
for $p_1, \ldots, p_r$ distinct primes and $k_1, \ldots, k_r \in \N$.

Then, 
$$ \ell(F) < 3 \log_2 \big( \sum_{j=1}^r k_j \big) + 9 \leq 3 \log_2 \log_2 |F| + 9 . $$
\end{thm}

Note that the second inequality is immediate from the fact that 
$$ \log_2 |F| = \sum_{j=1}^r k_j \log_2 p_j \geq \sum_{j=1}^r k_j . $$

The next two lemmas show how to find generating sets for $G^{(\ell)}$
contained in small balls. The first is a variant of \cite[Lemma 5.3]{TT24}.

\begin{lem} \label{lem:generate commutator}
Fix a positive integer $k>0$.

Let $S$ be a finite symmetric generating set for a group $G$.
Assume that $X \subseteq B_{ G, S}(r)$ generates a normal subgroup $H = \IP{ X} \lhd G$.

Then:
\begin{itemize}
\item Either $|B_{ G ,  S}( k (4r+2k) )| \geq 2^k$, 
\item or there is some $Y \subseteq B_{ G ,  S}( 4r+2k )$ such that $[H,H] = \IP{Y}$.
\end{itemize}
\end{lem}

\begin{proof}
For $g \in G$ we write $|g| = |g|_{S}$.

Define $Y_j = \{ g [x,y] g^{-1} \ : \ |g| \leq j \ , \ x,y \in X \}$ and $K_j = \IP{ Y_j }$.

{\bf Case I.} Suppose that $K_j = K_{j+1}$ for some $0 \leq j < k$.

In this case $s K_j s^{-1} \leq K_j$ for all $s \in S$, and specifically, 
$Y_0 \subseteq K_j \lhd H$.
The smallest normal subgroup of $H$ containing $Y_0$ is $[H,H]$.
Therefore, $[H,H] \lhd K_j$.  
Since $Y_j \subseteq [H,H]$ we have equality $[H,H] = K_j$. 
Since 
$$ |y| \leq 4 \max \{ |x| \ : \ x \in X \}  + 2j \leq 4r + 2k $$
for any $y \in Y_j$, the assertion follows.

{\bf Case II.} Suppose that $K_0 \lneq K_1 \lneq \cdots \lneq K_k$ are all strict subgroups.

In this case for each $1 \leq j \leq k$ we can choose some $y_j \in Y_j \setminus K_{j-1}$.
For $\eps \in \{0,1\}^k$ consider the elements 
$$ y(\eps) := y_1^{\eps_1} \cdots y_k^{\eps_k} . $$
Assume that $\eps \neq \delta \in \{0,1\}^k$.
Let $\ell$ be the maximal index for which $\eps_\ell \neq \delta_\ell$.
Without loss of generality assume that $\eps_\ell = 1$ and $\delta_\ell =0$.
If $y(\eps) = y(\delta)$, then 
$$ y_\ell =  ( y_1^{\eps_1} \cdots y_{\ell-1}^{\eps_{\ell-1} } )^{-1} \cdot y_1^{\delta_1} \cdots y_{\ell-1}^{\delta_{\ell-1} } 
\in K_{\ell-1}  $$
a contradiction!

This shows that the map $\{0,1\}^k \ni \eps \mapsto y(\eps)$ is injective, implying that 
$|B_{ G ,  S} ( k\rho ) | \geq 2^k$ for $\rho = \max \{ |y| \ : \ y \in Y_k \}$.
As before, $|y| \leq 4 r + 2k$ for any $y \in Y_k$, proving the assertion.
\end{proof}

We now iterate Lemma \ref{lem:generate commutator}
to find generating sets for further terms of the derived series.

\begin{lem} \label{lem:generate derived}
Fix a positive integer $k>0$.
Let $S$ be a finite symmetric generating set for a group $G$.

Assume that $X \subseteq B_{ G, S}(r)$ generates a normal subgroup $H = \IP{ X} \lhd G$.
Consider the derived series $H^{(0)} = H$ and $H^{(j+1)} = [H^{(j)}, H^{(j)}]$.

Then, for any $\ell>0$,
\begin{itemize}
\item either $|B_{ G ,  S}( 4^\ell k(r+k) )| \geq 2^k$, 
\item or there is some $Y \subseteq B_{ G ,  S}( 4^\ell (r+k) )$ such that $H^{(\ell)} = \IP{Y}$.
\end{itemize}
\end{lem}

\begin{proof}
Define inductively $r_0 = r$ and $r_{j+1} = 4 r_j + 2k$.
Note that $r_\ell +k < 4 (r_{\ell-1} + k) < \cdots < 4^\ell (r+k)$.

If $|B_{G,S}( k r_\ell ) | < 2^k$ then $|B_{G,S}(k (4r_j + 2k) ) | < 2^k$ for all $0 \leq j <\ell$.
With $X_0=X \subset B_{G,S}(r_0)$, Lemma \ref{lem:generate commutator} tells us that we can inductively find 
$X_{j+1} \subset B_{G,S}(r_{j+1})$ such that $H^{(j+1)} = \IP{ X_{j+1} }$,
for all $0 \leq j < \ell$.
This is precisely the required assertion.
\end{proof}

Recall that for a finitely generated nilpotent group $N$ we write $d(N)$ for the degree of the polynomial 
growth rate of any Cayley graph of $N$.  
Also recall the notation for the descending central series 
$\gamma_1 N = N$ and $\gamma_{j+1} N = [N, \gamma_j N]$.
For a finitely generated solvable group $G$ we write $h(G)$ for its Hirsch dimension. When $G$ is virtually nilpotent, $h(G)$ is actually the Hirsch length, see Remark \ref{rem:Hirsch length}.  
The Bass-Guivarc'h formula \cite{Bass72, Guivarch73} 
states that for any nilpotent group $N$ we have 
$$ d(N) = \sum_{j=1}^\infty j d(\gamma_j N / \gamma_{j+1} N)
= \sum_{j=1}^\infty h(\gamma_j N) . $$

Lemma \ref{lem:generate derived} can be used to bound the size of balls
by their intersections with elements of the derived series.

\begin{lem}
\label{lem:iterated derived growth}
Let $G$ be a group with a finite symmetric generating set $S$.
Let $m>0$ be a positive integer.

Assume that $G^{(j)}$ is finitely generated for all $j \in \N$, 
and define $k(j) = d(G^{(j)} / G^{(j+1)})$.
Define $h(-1)=0$ and $h(j) = \sum_{i=0}^j k(i)$.

Define $r(0)=b(0)=0$ and for $\ell > 0$ define
$$ r(\ell) = (m+1) \sum_{j=0}^{\ell-1} 4^j k(j) \AND 
b(\ell) = |B_{G,S}(4^{\ell-1} m(m+1) ) | . $$

Then, for all $\ell \in \N$, either $b(\ell) \geq 2^m$ or 
$$ |B_{G,S}(r(\ell) + r)| \geq 2^{h(\ell-1) } \cdot |B_{G,S}(r) \cap G^{(\ell)} |  $$
for all $r \in \N$.
\end{lem}

\begin{proof}
The proof is by induction on $\ell \in \N$.
When $\ell=0$ the assertion is $|B_{G,S}(r)| \geq |B_{G,S}(r) \cap G|$, so there is nothing to prove.

Assume the lemma holds for $\ell \in \N$ and we now prove it for $\ell+1$.

Let $H = G^{(\ell)}$.

First, assume that $X$ is a finite symmetric set that generates $H = \IP{X}$.
Let $k = k(\ell) = d(H/[H,H])$.
Write $\sqrt{K}=\{g\in G:g^n\in K\text{ for some }n>0\}$ the isolator of a subgroup $K$, and
let $\pi\colon H \to \Z^k \cong H / \sqrt{[H,H]}$ be the canonical surjective homomorphism.
Choose $x_1, \ldots, x_k \in X$ such that $\pi(x_1), \ldots, \pi(x_k) \in \Z^k \leq \Q^k$ are linearly independent over $\Q$.
For $\eps \in \{0,1\}^k$ set $x(\eps) = x_1^{\eps_1} \cdots x_k^{\eps_k}$.

Consider the map $\{0,1\}^k \ni \eps \mapsto \sqrt{[H,H]} x(\eps)$.
If $\sqrt{[H,H]} x(\eps) = \sqrt{[H,H]} x(\delta)$ for $\eps, \delta \in \{0,1\}^k$,
then $\sum_{j=1}^k (\eps_j-\delta_j) \pi(x_j) = 0$, so $\eps = \delta$.
Thus, the map $\{0,1\}^k \ni \eps \mapsto \sqrt{[H,H]} x(\eps)$ is injective.

If $B \subseteq [H,H]$, then injectivity of the above map implies that the set 
$E(B) = \{ y x(\eps) \ : \ y \in B \ , \ \eps \in \{0,1\}^k \}$ has size at least $|E(B)| \geq 2^k \cdot |B|$.

If $X \subseteq B_{G,S}(\rho)$ then $|x(\eps)| \leq \rho k$ for any $\eps \in \{0,1\}^k$.
Therefore, if $B \subseteq B_{G,S}(r) \cap [H,H]$ then $E(B) \subseteq B_{G,S} (r+\rho k)$.


Assume that $b(\ell+1) < 2^m$.
Lemma \ref{lem:generate derived} then tells us that we can choose
$X$ above such that $X \subseteq B_{G,S}(\rho)$ 
for $\rho = 4^\ell (m+1)$. (When $\ell=0$ we simply take $X=S$.)

Fix $r \in \N$ and set
$$ B = B_{G,S}(r) \cap [H,H] . $$
Thus,
$$ E(B) \subseteq B_{G,S}(r+\rho k) \cap H . $$
Also, $b(\ell) \leq b(\ell+1) < 2^m$, so by induction,
\begin{align*}
|B_{G,S}(r+\rho k+r(\ell))| 
&\geq 2^{h(\ell-1)} \cdot |B_{G,S}(r+\rho k) \cap H| \\
&\geq 2^{h(\ell-1)} \cdot |E(B)|
\geq 2^{h(\ell-1)+k} \cdot |B| .
\end{align*}

Since by definition
$$ h(\ell) = h(\ell-1)+k
\AND r(\ell+1) = r(\ell)+\rho k , $$
and since $[H,H]=G^{(\ell+1)}$, we conclude that
$$ |B_{G,S}(r(\ell+1)+r)|
\geq 2^{h(\ell)} \cdot
|B_{G,S}(r) \cap G^{(\ell+1)}| . $$
This is precisely the induction step.
\end{proof}

\begin{rem}
\label{rem:use of iterated derived}
We will require Lemma \ref{lem:iterated derived growth} in the
virtually nilpotent setting.

Assume that $G$ is a finitely generated group and that
$N \lhd G$ is a nilpotent normal subgroup of finite index
$[G:N] < \infty$.

Since $G$ is virtually polycyclic, all subgroups of $G$
are finitely generated.

Recall that for finitely generated virtually nilpotent groups
the Hirsch dimension coincides with the Hirsch length (see Remark \ref{rem:Hirsch length}).
In particular, the Hirsch dimension is additive along short
exact sequences of such groups.

Define $k(j) = d(G^{(j)} / G^{(j+1)})$
for all $j \in \N$, and define $h(-1)=0$ and
$h(j) = \sum_{i=0}^j k(i)$,
as in Lemma \ref{lem:iterated derived growth}.

Since $G^{(j)} / G^{(j+1)}$ is finitely generated abelian,
we have that
$$ k(j) = h(G^{(j)} / G^{(j+1)}) . $$

Thus, by additivity of the Hirsch length, for any $\ell \in \N$,
$$ h(G/G^{(\ell)})
= \sum_{j=0}^{\ell-1} h(G^{(j)} / G^{(j+1)})
= h(\ell-1) . $$

Also,
$$ h(G) = h(N)
= h(G/G^{(\ell)}) + h(G^{(\ell)}) . $$

We will require these observations below.
\end{rem}

\subsection{Torsion-free nilpotent groups}

\vspace{10pt}

\begin{lem} \label{lem:d ball is big}
Let $N$ be a finitely generated torsion-free nilpotent group. 

Then, for any finite symmetric generating set $S$ for $N$ we have 
$$ |B_{N,S}(d) | \geq 2^{h} \qquad \textrm{ for } h= h(N) \ , \ d=d(N) . $$
\end{lem}

\begin{proof}
For $j \in \N \setminus \{0\}$ let $d(j) = d( \gamma_j N / \gamma_{j+1} N )$.
Since $N$ is nilpotent, $d(j) = 0$ eventually.
Note that $h = \sum_{j=1}^\infty d(j)$.
The Bass-Guivarc'h formula \cite{Bass72, Guivarch73} states that 
$d = \sum_{j=1}^\infty j d(j)$. Recall that $\mathfrak n:=\bigoplus_{j\ge1}(\gamma_j N/\gamma_{j+1}N)\otimes\Q$ is a graded Lie algebra over $\Q$ of dimension $h$; choose a homogeneous basis of elements of respective weights $w_1,\dots,w_h$; so there are $d(j)$ weights equal to $j$. Define $a(j)$ by
$$ \prod_{j=1}^\infty (1- x^{j})^{-d(j)}=\sum_{j=0}^\infty a(j) x^j.$$
Jennings \cite{Jenn55} has shown that $a(j)$ is the dimension of the degree-$j$ part of the universal enveloping algebra of $\mathfrak n$, so $a(j)$ is the number of degree-$j$ monomials in indeterminates of respective degrees $w_1,\dots,w_h$.

Fix a finite symmetric generating set $S$ for $N = \IP{S}$ and let $b(r) = |B_{N,S}(r)|$. The cumulative Grigorchuk inequality (\cite{Grig89, Grig90} and \cite[Equation (3) and Lemma 2.5]{BG00}) gives
\[b(r)\ge\sum_{j=0}^r a(j) = \#\left\{\alpha\in\mathbb N^h:
\sum_{i=1}^h w_i\alpha_i\leq r\right\}.\]

In particular, every \(\alpha\in\{0,1\}^h\) satisfies
\(\sum_{i=1}^h w_i\alpha_i\leq d\), so $b(d)\ge 2^h$.
\end{proof}
Note that essentially the same argument gives, for every $k\ge1$,
\[
b(kd)\geq\frac{(2k+1)^h+1}{2};
\]
indeed, for every $\alpha\in\{0,\dots,2k\}^h$, either $\alpha$ or $(2k,\dots,2k)-\alpha$ satisfies $\sum_{i=1}^h w_i\alpha_i\le kd$.

\begin{thm}
\label{thm:solvable vir nilpotent}
Let $G$ be a finitely generated group with a finite index normal subgroup $N \lhd G$, $[G:N] < \infty$,
such that $N$ is torsion-free nilpotent and $G^{(\ell)} \lhd N$ for some $\ell \in \N$.

Then, for any finite symmetric generating set $S$ for $G$ we have 
$$ |B_{G,S}(4^\ell (h+1) d ) | \geq 2^{h} \qquad \textrm{ for } h=h(N) \ , \ d=d(N) . $$
\end{thm}

\begin{proof}
If $\ell=0$ then $G=N$ and Lemma \ref{lem:d ball is big} tells us that $|B_{G,S}(d)| \geq 2^h$, which 
is an even stronger bound than claimed.

So assume $\ell>0$.

Denote $H = G^{(\ell)}$ and set $\rho = 4^\ell (h+1)$.

Since $[G:N]<\infty$, 
we have that $h = h(G) = h(G/H) + h(H)$ (see Remark \ref{rem:use of iterated derived}).

If $|B_{G,S}(\rho d) | \geq 2^h$ then we are done, so assume that $|B_{G,S}(\rho d)| < 2^h$.

Since $h \leq d$, 
Lemma \ref{lem:generate derived} implies that there is some finite symmetric set 
$X \subseteq B_{G,S}(\rho)$ that generates $H = \IP{X}$.

$H$ is a torsion-free nilpotent group so Lemma \ref{lem:d ball is big} tells us that $|B_{H,X}(d(H))| \geq 2^{h(H)}$.
Since $|B_{G,S}(4^{\ell-1} h(h+1))| < 2^h$,
Lemma \ref{lem:iterated derived growth} now implies that 
\begin{align*}
|B_{G,S}(r(\ell) + \rho d(H) ) | & \geq 2^{h(G/H) } \cdot  | B_{G,S}(\rho d(H)) \cap H | \\
&\geq 2^{h(G/H)} \cdot | B_{H,X}(d(H)) | \\
& \geq 2^{h(G/H)} \cdot 2^{h(H)} = 2^h ,
\end{align*}
where 
$$ r(\ell) = (h+1) \sum_{j=0}^{\ell-1} 4^j k(j) \qquad k(j) = d(G^{(j)} / G^{(j+1)}) . $$
Now,
\begin{align*}
r(\ell) & \leq 4^{\ell-1} (h+1) \sum_{j=0}^{\ell-1} k(j)  = 4^{\ell-1} (h+1) h(G/H) .
\end{align*}
Also, using the Bass-Guivarc'h formula \cite{Bass72, Guivarch73},
since $\gamma_j H \lhd \gamma_j N$ for all $j$,
we have that 
$$ d(N) - d(H) \geq h(N) - h(H) = h(G/H) . $$
Therefore, 
$$ r(\ell) + \rho d(H) \leq 4^{\ell-1} (h+1) h(G/H) + 4^{\ell} (h+1) d(H) \leq 4^\ell (h+1) d , $$
which leads to the desired conclusion
$$ |B_{G,S}( 4^\ell (h+1) d ) | \geq 2^{h} . $$
\end{proof}

\subsection{Main growth result}

The next lemma provides a lower bound on the growth of a virtually nilpotent 
group.  The main novelty is that the lower bound does not depend on the index
of the nilpotent subgroup, rather on features of the RS-witness of the quotient.

\begin{lem} \label{lem:RS growth lower bound}
Assume that $G$ is a finitely generated virtually nilpotent group with a torsion-free nilpotent normal subgroup $N \lhd G$
of finite index $[G:N] < \infty$. 

Let $d = d(N)$ and $h = h(N)$. 

Let $F$ be a finite group with some homomorphism $\pi : G \to F$
such that $\Ker \pi = N$ and $\pi(G) \lhd F$.
Let $\lambda = \lambda(F)$ and let
$$ \{1\} = Q_{\lambda+1} \lhd R_\lambda \lhd \cdots \lhd Q_1 \lhd R_0 = F $$ 
be an RS-witness for $F$.  
For $1 \leq j \leq \lambda$ define  $D_j =  \diam(Q_j / R_j)$
and for $0 \leq j \leq \lambda$ define $\ell(j) = \ell(R_j / Q_{j+1})$.
Define 
$$ L = \sum_{j=0}^\lambda \ell(j) \AND D = \prod_{j=1}^\lambda (2 D_j + 1) $$
as well as $r = 4^{L} D (h+1)^{\lambda +1} d$.

Then, for any finite symmetric generating set $S$ for $G$,
$$ |B_{G,S}(r)| \geq 2^h . $$
\end{lem}

\begin{proof}
The proof is by induction on $\lambda=\lambda(F)$.

If $h=0$ then the assertion is immediate, so assume that $h>0$.

When $\lambda=0$, the group $F$ is solvable of derived length
$\ell(0)$.  Thus, $G^{(\ell(0))}\lhd N$, and Theorem \ref{thm:solvable vir nilpotent} states that
$|B_{G,S}(4^{\ell(0)}(h+1)d)| \geq 2^h$ which is precisely the assertion for $\lambda=0$.

Assume now that $\lambda=\lambda(F)>0$, and that the assertion holds
for finite groups of smaller non-solvable length.

Set
$$
\ell=\ell(0) \ , \qquad
\rho=4^\ell(h+1) \ , \qquad
H=G^{(\ell)} \ , \qquad
M=H\cap N ,
$$
and write $h'=h(M)$ and $d'=d(M)$.

Assume towards a contradiction that
$|B_{G,S}(r)|<2^h$ where $r = 4^{L} D (h+1)^{\lambda +1} d$.

Since $h\leq d$, we have $\rho h\leq r$.
Thus, if $\ell>0$, Lemma \ref{lem:generate derived} provides a finite symmetric generating set
$X\subseteq B_{G,S}(\rho)$ for $H$;
if $\ell=0$, we simply take $H=G$ and $X=S$.

Since $F/Q_1$ has derived length $\ell$, we have that $\pi(H)=\pi(G)^{(\ell)} \leq Q_1$.
Also, $\pi(H)\lhd F$, because $\pi(H)$ is characteristic in $\pi(G) \lhd F$.

Define
$$
K=H\cap\pi^{-1}(R_1).
$$
Then,
$H/K \cong \pi(H)R_1/R_1 \lhd Q_1/R_1$.
Since a normal subgroup of a semi-simple group is a direct factor, hence a quotient, we get $\diam(H/K)\leq \diam(Q_1/R_1) = D_1$.
Thus, by \cite[Lemma 2.3]{GT25}, there is a finite symmetric generating set $Y$ for $K = \IP{Y}$
such that
$$
Y\subseteq B_{H,X}(2D_1+1)
\subseteq B_{G,S}\big((2D_1+1)\rho\big).
$$

Now, consider the finite group $R_1$ with the homomorphism $\pi \big|_K : K \to R_1$.
It is immediate that $\Ker \pi \big|_K = M$ and that $\pi(K) = \pi(H) \cap R_1 \lhd R_1$.
Also, $M$ is torsion-free nilpotent and has finite index in $K$.

The normal series 
$$ \{1\}=Q_{\lambda+1}\lhd R_\lambda \lhd\cdots\lhd Q_2\lhd R_1 $$
shows that $\lambda(R_1) \leq \lambda-1$. Conversely, the terms of the RS-series of $R_1$ are characteristic in $R_1$, hence normal in $F$; placing $F \rhd Q_1 \rhd R_1$ above them gives $\lambda \leq \lambda(R_1)+1$. Thus $\lambda(R_1) = \lambda-1$, and the displayed series is an RS-witness for $R_1$.
By the induction hypothesis,
$$ |B_{K,Y}(r')|\geq 2^{h'} $$ 
for
$$ r'= 4^{\sum_{j=1}^{\lambda}\ell(j)} (h'+1)^\lambda d' \prod_{j=2}^{\lambda}(2D_j+1)
= 4^{L-\ell} D (h'+1)^{\lambda} d' \cdot \frac{1}{2 D_1 + 1} . $$
In particular,
$$ |B_{G,S}\big(\rho(2D_1+1)r'\big)\cap H|
\geq |B_{K,Y}(r')|
\geq 2^{h'} .
$$

Now,
since $NH/H\cong N/M$ has finite index in $G/H$, we have
$$ h(G/H)=h(N/M)=h-h'. $$
For $0\leq j<\ell$, write
$k(j)=d(G^{(j)}/G^{(j+1)})$,
and as in Lemma \ref{lem:iterated derived growth}, set
$$ r(\ell)=(h+1)\sum_{j=0}^{\ell-1}4^j k(j). $$
When $\ell=0$, set $r(0)=0$.
Since
$$ \sum_{j=0}^{\ell-1}k(j)=h(G/H)=h-h', $$
we have that $r(\ell)\leq \rho(h-h')$.

If $\ell>0$, our assumption on $B_{G,S}(r)$ implies that
$$
|B_{G,S}(4^{\ell-1}h(h+1))|<2^h .
$$
Thus, Lemma \ref{lem:iterated derived growth}  gives
\begin{align*}
|B_{G,S}\big(r(\ell)+\rho(2D_1+1)r'\big)| & \geq 2^{h-h'} |B_{G,S}\big(\rho(2D_1+1)r'\big)\cap H| 
\geq 2^{h-h'}2^{h'}=2^h .
\end{align*}
When $\ell=0$, the same conclusion follows directly from
$H=G$, $h'=h$ and $r(0)=0$.

Since $M \lhd N$, we have $\gamma_j M \lhd \gamma_j N$ for all $j$.
Therefore, by the Bass-Guivarc'h formula \cite{Bass72, Guivarch73}, $d-d' \geq h-h'$.
Thus, we obtain
\begin{align*}
r(\ell)+\rho(2D_1+1)r' & \leq \rho \big(h-h' + 4^{L-\ell} D (h'+1)^\lambda d'  \big)
\\
& \leq \rho 4^{L-\ell} D (h+1)^\lambda (h-h' + d') \leq r .
\end{align*}
This contradicts $|B_{G,S}(r)|<2^h$, completing the induction.
\end{proof}

\subsection{A torsion-free nilpotent section with small index}

The following result is a simplified version of \cite[Proposition 3.20]{TT24}, which is itself a more detailed and quantitative version of \cite[Theorem 9.8]{mann.book}.
\begin{prop}\label{prop:mann}
Let $G$ be a finitely generated virtually nilpotent group, and let $K\lhd G$ be a normal torsion-free nilpotent subgroup of finite index $[G:K]<\infty$. Write $h=h(K)$. Then there exists a normal subgroup $N\lhd G$ containing $K$ such that $G/N$ is isomorphic to a finite subgroup of $\mathsf{GL}(h,\Z)$ and, writing $T$ for the set of torsion elements in $N$, we have that $T\lhd G$ and $N/T$ is a torsion-free nilpotent group with step at most that of $K$.
\end{prop}

\subsection{Main growth bounds}

The following is our main lower bound for the size of 
balls whose radius is not too large, in a virtually nilpotent group.

\begin{thm} \label{thm:vir nilpotent}
There exists a universal constant $C>0$ such that the following holds.

Let $G$ be a finitely generated virtually nilpotent group with $d(G) \geq 3$.

Then, for any finite symmetric generating set $S$ for $G = \IP{S}$ it holds that
$$ |B_{G,S}(r )| \geq 2^{ \sqrt{d(G)} } $$
for some positive integer $r$ satisfying
$$ \log r \leq C \log^5 d(G) \cdot \log \log d(G) . $$
\end{thm}

\begin{proof}
Let $K \lhd G$ be a normal torsion-free nilpotent subgroup of finite index $[G:K] < \infty$. We have $h:=h(K)\ge3$ by the Bass-Guivarc'h formula \cite{Bass72, Guivarch73} and \eg \cite[Lemma 3.23]{HT24}. Proposition \ref{prop:mann} implies that there exists a normal subgroup $N\lhd G$ containing $K$ such that $G/N$ is isomorphic to a finite subgroup of $\mathsf{GL}(h,\Z)$ and, writing $T$ for the set of torsion elements in $N$, we have that $T\lhd G$ and $\bar N : = N/T$ is a torsion-free nilpotent group.

Let $S$ be a finite symmetric generating set for $G =  \IP{S}$.
Let $\bar S$ be the projection of $S$ into $\bar G : = G/T$.

Let $F = \bar G / \bar N\cong G/N$.  
Let $\lambda = \lambda(F)$ and $d= d(\bar N)$.
Since $T \cap K = \{1\}$, the group $T$ is finite and $K$ embeds in $\bar N$ as a subgroup of finite index, so $h(\bar N) = h$;
and since moreover $[G:N] < \infty$, we have that $d = d(G)$.
As in Lemma \ref{lem:RS growth lower bound}, let
$$ \{1\} = Q_{\lambda+1} \lhd R_\lambda \lhd \cdots \lhd Q_1 \lhd R_0 = F $$
be an RS-witness for $F$.
For $1 \leq j \leq \lambda$ define  $D_j =  \diam(Q_j / R_j)$
and for $0 \leq j \leq \lambda$ define $\ell(j) = \ell(R_j / Q_{j+1})$.
Define 
$$ L = \sum_{j=0}^\lambda \ell(j) \AND D = \prod_{j=1}^\lambda (2 D_j + 1) $$
and $r = 4^{L} D (h+1)^{\lambda +1} d$.
Then, Lemma \ref{lem:RS growth lower bound} states that $|B_{\bar G, \bar S}(r)| \geq 2^h$.

We now move to bound $L, D$ and $\lambda$ (and therefore $r$) from above. 

Theorem 5.9 of \cite{FLP19} states that
$$ \lambda \leq 1+ \lfloor \log_5 (h/2) \rfloor . $$

Lemma \ref{lem:diam semi-simple} shows that for any $1 \leq j \leq \lambda$,
$$ \log D_j = \log \diam(Q_j/R_j) \leq C \log^4 (h+2) \cdot \log\log (h+2)  $$
for some universal constant $C>0$.

Glasby's bound, Theorem \ref{thm:Glasby}, states that for any $0 \leq j \leq \lambda$, 
$$ \ell(j) = \ell(R_j / Q_{j+1} ) \leq 3 \log_2 \log_2 |R_j / Q_{j+1}| + 9 \leq 
3 \log_2 \log_2 (|F|+1) + 9 . $$
(If $R_j/Q_{j+1}$ is trivial, then $\ell(j) = 0$.)
Minkowski's Lemma, stated as Lemma 1 of Lecture I in Serre's notes \cite{Serre07}, 
implies that the canonical map $\mathsf{GL}(h,\Z) \geq F \to \mathsf{GL}(h,\Z/3\Z)$ is injective.
Therefore, $\log_2 (|F|+1) \leq h^2 \cdot \log_2 3 + \log_2 (4/3)\le2h^2\cdot \log_2 3$ 
(much better bounds are available, but this will suffice for our purposes).

Combining the above bounds yields
\begin{align*}
L & \leq (\lambda+1) \big( 6 \log_2 h + 3 \log_2 \log_2 3 + 12 \big) , \\
\log D & \leq \lambda \cdot C_1 \log^4 (h+2) \cdot \log \log (h+2) , \\
\log r & = L \log 4 + \log D + (\lambda+1) \log (h+1) + \log d \\
& \leq C_2 \log^5 (h+2) \cdot \log \log (h+2) + \log d \\
& \leq C_3 \log^5 d \cdot \log\log d + \log d ,
\end{align*}
for some universal constants $C_1,C_2,C_3>0$,
where we have used $h \leq d$.
The proof is now completed by noting that $d \leq h^2$.
\end{proof}

From Theorem \ref{thm:vir nilpotent} we deduce that 
the dimension of groups of small growth is finite.

\vfill\pagebreak

\begin{thm}
\label{thm:finite dim redone}
There is a universal constant $\eps>0$ such that the following holds.

Let $G$ be a finitely generated group with $\dim(G) = \infty$.

Then, 
$$ \limsup_{r \to \infty} \frac{ ( \log \log |B_{G,S}(r) | )^5 \cdot \log \log r }{ \log r  } > \eps  $$
for any finite symmetric generating set $S$ for $G = \IP{S}$.
\end{thm}

\begin{proof}
If $G$ has exponential growth then the growth bound is immediate,
so we may assume that $G$ has sub-exponential growth.

Let $S$ be a finite symmetric generating set for $G$.

Since $\dim(G) = \infty$, we can find positive integers $d_n \nearrow \infty$ 
and $K_n \lhd G$ such that $d(G/K_n) = d_n$ and $G/K_n$ is virtually nilpotent.

Fix $n$ such that $d_n \geq 3$ and set $\bar G = G/K_n$. 
Let $\bar S$ be the projection of $S$ into $\bar G$.
Theorem \ref{thm:vir nilpotent} tells us that there is some universal constant $C>0$ 
such that for
$$ r_n = \lfloor  \exp \Big(  C \log^5 d_n \cdot \log \log d_n \Big) \rfloor $$
we have 
$$ \log \log |B_{G,S}(r_n) | \geq \log \log |B_{\bar G , \bar S}(r_n) | \geq \tfrac12 \log d_n +  \log \log 2 . $$
There is some universal constant $\eps'>0$ such that 
$$ \log d_n \geq  \eps' \Big( \frac{\log r_n}{\log \log r_n }  \Big)^{1/5} , $$
which implies the required assertion.
\end{proof}

Theorem \ref{thm:finite dim redone} immediately implies 
Theorem \ref{thm:finite dim}.

\section{Just-infinite groups}

\label{scn:JI}

In this section we prove Corollary \ref{cor:JI-reduction}. This completes and extends, for groups of small growth, Grigorchuk's proposed reduction of the gap conjecture to just-infinite groups.

Write (JI) for the group property of being just infinite.

In the proof we will refer to the group properties (GAPSY), (SIRVN) and (IRVN) defined by Grigorchuk in \cite[Definitions 2.10-2.12]{Grig26}. The only features of these properties we need are that (GAPSY) $\subset$ (SIRVN) $\subset$ (IRVN) and that every (IRVN) group $G$ satisfies $\dim(G)=\infty$, both of which are immediate from the definitions.

\begin{proof}[Proof of Corollary \ref{cor:JI-reduction}]
Trivially \eqref{JI1} implies \eqref{JI2}, so suppose \eqref{JI2} holds, that is suppose that every (JI) group with small growth is virtually indicable.

First, suppose $G$ is a (JI) group with small growth. Since $G$ is virtually indicable by hypothesis, let $N$ be a finite-index normal subgroup that surjects onto $\Z$. Then $[N,N]\lhd G$ has infinite index, so is trivial because $G$ is (JI). Hence every (JI) group with small growth is virtually abelian, and in particular has polynomial growth.

Now suppose for a contradiction that $G$ is a group with small growth but not polynomial growth. By \cite[Theorem 3.3]{Grig26}, either $G$ has a (JI) section with small growth but not polynomial growth, or it has a (GAPSY) quotient with small growth. However, the first possibility is ruled out by the previous paragraph, whilst the second possibility is ruled out by Theorem \ref{thm:finite dim redone} and the fact that (GAPSY) groups have infinite dimension.
\end{proof}

\bibliographystyle{abbrv}
\bibliography{smallgrowth}

\end{document}